\documentclass[12pt, reqno]{amsart}
\usepackage{amsmath, amssymb, latexsym, amsthm, amscd, mathrsfs, stmaryrd}
\usepackage{amsfonts, mathrsfs}
\usepackage{mathtools}
\usepackage[title, titletoc, toc]{appendix}
\usepackage[all]{xy}
\usepackage{soul}
\usepackage{tikz}
\usetikzlibrary{arrows}
\usetikzlibrary{calc}
\usepackage{pgfplots}
\pgfplotsset{compat=1.17}
\usepackage{cite}
\usepackage{enumerate}
\usepackage{tikz-cd}
\usepackage{yhmath}
\usepackage{faktor}
\usepackage{xcolor}

\newtheoremstyle{noparens}%
{}{}%
{\itshape}{}%
{\bfseries}{.}%
{ }%
{\thmname{#1}\thmnumber{ #2}\mdseries\thmnote{ #3}}
\theoremstyle{noparens}
\newtheorem{Def}[subsubsection]{Definition}
\newtheorem{rem}[subsubsection]{Remark}
\newtheorem{prop}[subsubsection]{Proposition}
\newtheorem{thm}[subsubsection]{Theorem}
\newtheorem{lem}[subsubsection]{Lemma}
\newtheorem{cor}[subsubsection]{Corollary}

\newcommand{\mbf}{\mathbf}
\newcommand{\mfk}{\mathfrak}

\newcommand{\mcal}{\mathcal}
\newcommand{\mbb}{\mathbb}
\newcommand{\mrm}{\mathrm}

\newcommand{\End}{\mrm{End}}
\newcommand{\red}{\mrm{red}}
\newcommand{\MH}{\mcal{MH}_n}

\usepackage{color}

\usepackage{etoolbox}

\makeatletter
\patchcmd{\@setaddresses}
  {\nobreak\addvspace\bigskipamount}
  {\par\penalty0\addvspace\bigskipamount}
  {}
  {\PackageWarning{addressbreak}
     {Could not patch author-address spacing}}
\makeatother

\allowdisplaybreaks

\title{A new realization of mirabolic Hecke algebra}
\author{Zhaobing Fan}
\address{School of Mathematical Sciences\\ Harbin Engineering University, Harbin, China 150001}
\email{fanzhaobing@hrbeu.edu.cn}
\author{Ming Liu}
\address{School of Artificial Intelligence\\ Jianghan University, Wuhan, China 430056}
\email{ming.l1984@gmail.com}
\author{Haitao Ma}
\address{School of Mathematical Sciences\\ Harbin Engineering University, Harbin, China 150001}
\email{hmamath@hrbeu.edu.cn}
\author{Zhicheng Zhang}
\thanks{All authors contributed equally to this work.}
\address{School of Mathematical Sciences\\ Harbin Engineering University, Harbin, China 150001}
\email{zhichengzhang@hrbeu.edu.cn}

\date{}

\begin{document}
\raggedbottom
	\begin{abstract}
    We first use the Fourier transform to prove that the mirabolic Hecke algebra is isomorphic to a direct sum of matrix algebras over Hecke algebra of type $A$.
    Based on this isomorphism, we introduce the thin flag variety and provide a new realization of mirabolic Hecke algebra by a convolution algebra over
    the pair of thin flags. Finally, as an application, we give a geometric approach to Wan's duality in \cite{W26}.
	\end{abstract}

\maketitle
\tableofcontents

\section{Introduction}
Let $G$ be a split connected reductive group over $\mathbb F_q$ and $B$ be a Borel subgroup. Iwahori identified the double coset algebra associated with
$B\backslash G/B$ with the finite Hecke algebra of the Weyl group of $G$ \cite{Iwahori64}. 
A milestone in geometric representation theory is the geometric realization of the associated Iwahori-Hecke algebra of $G$, by using the category of G-equivariant perverse sheaves on the product variety of two copies of the complete flag variety of $G$. The simple objects in this category provided the celebrated Kazhdan-Lusztig basis of the Hecke algebra. This geometric approach helps solve many difficult problems in representation theory related to the Iwahori-Hecke algebra. 
For example, the classification of unipotent character sheaves by the two-sided Kazhdan-Lusztig cells and the positivity conjecture  for the structure constants of the Kazhdan-Lusztig basis.

One may ask if we can establish geometric realization for other algebras in representation theory.
There are two modifications that lead to non-trivial results as we explain in the following.

One way is to replace the complete flag with the $n$-step partial flag variety. 
For $G=GL_n$, Beilinson, Lusztig and MacPherson utilized an analogous construction to establish a geometric realization of quantum Schur algebras\cite{BLM}. 
They further showed that the modified quantum $\mathfrak{gl}_n$ can be seen as an inverse limit of quantum Schur algebras and obtained the quantum group $U_q(\mathfrak{gl}_n)$
by completion. As a consequence, Grojnowski and Lusztig established a geometric approach for the quantum Schur-Weyl duality\cite{GL92}, which had been established by Jimbo algebraically\cite{J86}. The generalization to other classical groups and affine setting can be found in \cite{BKLW18},\cite{FL15}, \cite{FLLLW20}, \cite{GV}, \cite{Lu99}.

Another direction is to vary the group $G$. 
Solomon replaced the group $GL_n$ by the affine transformation group $GA_n$, which can be seen as the mirabolic subgroup of $GL_{n+1}$, 
and studied the double coset algebra associated with $B\backslash GA_n/B$, where $B$ is the Borel subgroup of $GL_n$. This algebra is called mirabolic Hecke algebra and is denoted $\mcal {MH}_n$. 

Motivated by the classification of the mirabolic character sheaves, Travkin initiated the study of geometric realization of $\MH$, by considering the category of $GL_n$-equivariant perverse sheaves on $\mcal Y_n\times \mcal Y_n\times V$, where $\mcal Y_n$ is the complete flag variety and $V$ is a natural representation of $GL_n$. Through convolution, he realized $\MH$ as a $\mcal H_n$-bimodule and constructed its Kazhdan-Lusztig basis of $\MH$\cite{T}. Rosso subsequently extended this geometric realization to the algebra structure of $\mathcal{MH}$\cite{R14}. This geometric realization also recovered the classification of irreducible representations of the mirabolic Hecke algebra obtained in \cite{Si}. Extending this construction to partial flag varieties $\mcal X_{n, r}$, Rosso introduced the mirabolic quantum Schur
algebra and gave an algebraic approach to mirabolic Schur-Weyl duality\cite{R18}. In \cite{FZM25}, we provided the geometric realization of mirabolic Schur-Weyl duality. 

Recently, Wan introduced a new presentation of the mirabolic Hecke algebra, providing further information on its structure and representation theory\cite{W26}. 
In particular, Wan established a new Schur-Weyl type duality between mirabolic Hecke algebra and the quantum groups $U_v(\mathfrak{gl_r})$. 
In subsequent work, Chen, Liu, Wan, and Yu proved that $\MH$ is a cellular algebra by constructing an explicit cellular basis\cite{CLWY26}. 

The aim of this paper is to provide a geometric realization of Wan's new duality. 
However, two fundamental obstacles must be overcome to achieve this goal.
First, Wan's new presentation involves the generators $T_i$ and $P_j$ for $1\leq i\leq n-1$, $1\leq j\leq n$. 
The generator $T_i$ can be interpreted as characteristic functions of the orbits, a geometric interpretation of $P_j$ is not apparent.
Second, new geometric realizations of $\MH$ and the Fock space are needed. Although the space of $GL_n$-invariant functions on $\mcal X_{n, r}\times \mcal Y_n\times V$ 
admits commuting right $\MH$-action and a left $U_v(\mathfrak{gl_r})$-action, it is not isomorphic to the Fock space. 

To address these difficulties, we introduce thin flag varieties and compare $\MH$ and the 
direct sum of convolution algebras on the pair of thin flag varieties by Fourier transform on it.
We then define the associated Fock space and compare the actions on it with those in \cite{W26}.

Let us explain our results more precisely. Let $V_k$ be a $k$-dimensional vector space over $\mbb F_q$ and $G_k=GL_k(\mbb F_q)$.

For fixed positive integers $n$ and $k$, a $n$-step thin flag in $V_k$ is a partial flag
$$
L:0\subseteq L_1\subseteq L_2\subseteq \cdots \subseteq L_n=V_k
$$
with $\dim (L_i/L_{i-1})\leq 1$. Let $\mathcal{Z}_{n,k}$ be the set 
$$
\mathcal{Z}_{n,k}=\{L=(0\subseteq L_1\subseteq \cdots \subseteq L_{n-1}\subseteq L_n=V_k)\mid \dim (L_i/L_{i-1})\leq 1\}.
$$ 
The variety $\mcal Z_{n,k}$ admits a natural $G_k$-action and therefore $\mcal Z_{n, k}\times \mcal Z_{n, k}$ admits a diagonal $G_k$-action.
Let $\mcal M_{n, k}=\mbb C(v)_{G_k}(\mcal Z_{n, k}\times \mcal Z_{n, k})$, one of our results is the following algebra isomorphism (Proposition \ref{matrix-thin}):
$$
\bigoplus_{k=0}^n\mrm{Mat}_{\binom{n}{k}}(\mcal H_k)\to \bigoplus_{k=0}^n \mcal M_{n, k}.
$$
To prove that this is a realization of $\MH$, we use the Fourier transform to obtain the following theorem:
\begin{thm}(Theorem \ref{fourier iso})
    We have the following algebra isomorphism:
    $$
    \Gamma_n:\mcal {MH}_{n}\to \bigoplus_{k=0}^{n}\mathrm{Mat}_{\binom{n}{k}}(\mcal H_{k}).
    $$
\end{thm}
An algebraic approach for this isomorphism is obtained in \cite{CLWY26}. 
Combining the two isomorphisms yields a geometric realization of $\MH$ as the convolution algebra
$$
\bigoplus_{k=0}^n \mcal M_{n, k}.
$$
This realization also provides a geometric interpretation of $P_j$. 

Using this construction, we realize the Fock space in Wan's duality as
$$
\bigoplus_{k=0}^{n}\mbb C(v)_{GL_k}(\mcal X_{r, k}\times \mcal Z_{n, k}).
$$
We compute explicit formulas for the right $\MH$-actions and left $U_v(\mathfrak{gl}_r)$-action. Finally, applying Pouchin's theorem in \cite{P}, we establish the required double centralizer property, thereby obtaining a geometric realization of Wan's duality.

\subsection*{Acknowledgment} Z. Fan was partially supported by the National Natural Science Foundation of China (No.12631002). We would like to thank Jinkui Wan for enlightening conversations.The authors used AI tools to polish the exposition, ensure consistency of notation, and assist with proofreading. 
The authors take full responsibility for the content of this paper.
\section{Fourier Transform of mirabolic Hecke algebra}

\subsection{The algebra $\mcal E_n$}
Let $\mathbb{F}_q$ be a finite field with $q$ elements, and $v$ be an indeterminate. 
In the rest of this section, we fix a prime power $q$ and set $v=\sqrt q$. Therefore, we actually work over $\mbb C$.

Fix an integer $n$, let $V_n$ be the $n$-dimensional vector space over $\mbb F_q$ and $V_n^*$ is its dual space.

Recall the complete flag variety $\mathcal Y_n$ in $V_n$:
$$
\mathcal{Y}_{n}=\{L=(0\subset L_1\subset \cdots \subset L_{n-1}\subset L_n=V_n)\mid \dim (L_i/L_{i-1})= 1\}.
$$
$\mcal Y_n$ admits a natural $G=GL_n(\mbb F_q)$-action and induces the diagonal $G$-action on $\mcal Y_n\times \mcal Y_n\times V_n$.
The linear space $\mathcal{MH}_n=\mbb C_{G}(\mcal Y_n\times \mcal Y_n\times V_n)$ consists of  
all $\mbb C$-valued $G$-invariant functions on $\mcal Y_n\times \mcal Y_n\times V_n$.
The mirabolic Hecke algebra $\mcal {MH}_n$ is the associative $\mbb C$-algebra with multiplication $\ast$ defined by:
for any $f, g\in \mcal{MH}_n$, $F, F'\in \mcal Y_n$ and $w\in V_n$,
$$
f\ast g(F, F',w)=\sum_{F''\in \mcal Y_n, \mu\in V_n}f(F, F'', \mu)g(F'', F', w-\mu).
$$

Define a $G$-action on $V_n^*$ by $g\cdot \xi(u)=\xi(g^{-1}u)$, for any $g\in G, \xi\in V_n^*$ and $u\in V_n$. 
Let $\mcal E_{n}=\mbb C_{G}(\mcal Y_n\times \mcal Y_n\times V_n^*)$. 
When $v$ is specialized to $\sqrt{q}$, we define a convolution product on $\mcal E_n$ as follows.
For any $(F, F',\xi)\in \mcal Y_n\times \mcal Y_n\times V_n^*$ and $f, g\in \mcal E_n$,
$$
 f\diamond g(F, F', \xi)=\sum_{F''\in \mcal Y_n}f(F, F'', \xi)g(F'', F', \xi).
$$

Choose a nontrivial additive character $\psi:\mbb F_q\to \mbb C^{\times}$. 
Utilizing the Fourier transform on additive group $V_n$, we obtain the following proposition.
\begin{prop}\label{first fourier}
There is an algebra isomorphism
$$
\mcal F_{n}:\MH\to \mcal E_n.
$$
For any $f\in \MH$ and $(F, F',\xi)\in  \mcal Y_n\times \mcal Y_n\times V_n^*$
$$
\mcal F_n(f)(F, F',\xi)=\sum_{w\in V_n}\psi(\xi(w))f(F, F', w).
$$
\end{prop}
\begin{proof}
    We first prove $\mcal F_{n}(f)$ is a $G$-invariant function for each $f\in \MH$.
     For any $h\in G$ and $(F, F', \xi)\in  \mcal Y_n\times \mcal Y_n\times V_n^*$,
    \begin{align*}
        \mcal F_{n}(f)(h\cdot F, h\cdot F', h\cdot \xi)=&\sum_{w\in V_n}\psi(h\cdot \xi(w))(f)(h\cdot F, h\cdot F', w)\\
        =&\sum_{w\in V_n}\psi(\xi(h^{-1}w))(f)(h\cdot F, h\cdot F', w)\\
        =&\sum_{u=h^{-1}w\in V_n}\psi(\xi(u))(f)(h\cdot F, h\cdot F', hu)\\
        =&\sum_{u\in V_n}\psi(\xi(u))(f)(F, F', u)\\
        =&\mcal F_{n}(f)(F, F',\xi).
    \end{align*}
    
    Next, we prove this map is an algebra homomorphism.
    For any $f, g\in \MH$ and $(F, F', \xi)\in  \mcal Y_n\times \mcal Y_n\times V_n^*$,
    \begin{align*}
        \mcal F_n(f\ast g)(F, F',\xi)=&\sum_{w\in V_n}\psi(\xi(w))(f\ast g)(F, F', w)\\
        =&\sum_{w\in V_n}\psi(\xi(w))\sum_{F''\in \mcal Y_n, u\in V_n}f(F, F'', u)g(F'', F', w-u)\\
        =&\sum_{\substack{x, u\in V_n\\x+u=w}}\psi(\xi(x+u))\sum_{F''\in \mcal Y_n}f(F, F'', u)g(F'', F', x)\\
        =&\sum_{F''\in \mcal Y_n}\sum_{u}\psi(\xi(u))f(F, F'', u)\sum_{x}\psi(\xi(x))g(F'', F', x)\\
        =&\mcal F_n(f)\diamond \mcal F_n(g)(F, F', \xi).
    \end{align*}

    We consider the map
    $$
    \mcal F_n^{-1}:\mcal E_n\to \MH
    $$
    by sending any $f'\in \mcal E_n$ to 
    $$
    \mcal F_n^{-1}(f')(F, F',w)=q^{-n}\sum_{\xi\in V_n^*}\psi(-\xi(w))f'(F, F',\xi).
    $$
    By a similar calculation, this map is also an algebra homomorphism.
    Applying this map to $\mathcal{F}_n(f)$, we obtain
    \begin{align*}
          \mcal F_n^{-1}(\mcal F_n(f))(F, F',w)&=q^{-n}\sum_{\xi\in V_n^*}\psi(-\xi(w))\mcal F_n(f)(F, F',\xi)\\
          &=q^{-n}\sum_{\xi\in V_n^*}\psi(-\xi(w))\sum_{u\in V_n}\psi(\xi(u))f(F, F', u)\\
          &=q^{-n}\sum_{\xi\in V_n^*, u\in V_n}\psi(\xi(u-w))f(F, F', u)\\
          &=q^{-n}\sum_{\xi\in V_n^*}\psi(\xi(0))f(F, F', w)\\
          &=f(F, F', w)
    \end{align*}
    The fourth identity holds since 
    $$
    \sum_{\xi\in V_n^*}\psi(\xi(u))=
    \begin{cases}
    q^n& \text{ if } u=0,\\
    0& \text{ otherwise}.
    \end{cases}
    $$
    Applying $\mcal F_n$ to $\mcal F_n^{-1}$, we have
        \begin{align*}
          \mcal F_n(\mcal F_n^{-1}(f'))(F, F',\xi)&=\sum_{w\in V_n}\psi(\xi(w))\mcal F^{-1}_n(f')(F, F',w)\\
          &=q^{-n}\sum_{w\in V_n}\psi(\xi(w))\sum_{\eta \in V_n^{*}}\psi(-\eta(w))f'(F, F', \eta)\\
          &=q^{-n}\sum_{\eta\in V_n^*, w\in V_n}\psi(\xi-\eta(w))f'(F, F', \eta)\\
          &=f'(F, F', \xi).
    \end{align*}
    Thus $\mcal F_{n}^{-1}$ is the inverse of $\mcal F_n$ and $\mcal F_n$ is an algebra isomorphism.
\end{proof}
\subsection{The Fourier basis}
We now investigate the structure of $\mcal E_n$ in more detail.

For $n\geq 2$, the group $G$ act on $V^*_n$ has two orbits $\{0\}$ and $V_n^*\setminus\{0\}$.
So there is a decomposition of $\mcal E_n$
$$
\mcal E_n=\mbb C_{G}(\mcal Y_n\times \mcal Y_n\times \{0\})\oplus \mbb C_{G}(\mcal Y_n\times \mcal Y_n\times (V_n^*\setminus \{0\})).
$$
By definition, both summands are subalgebras. 
For the first summand, it is isomorphic to the classical Hecke algebra $\mcal H_n$.
For the second summand, we fix $0\neq \xi\in V_n^*$ and denote its stabilizer by $P_n$. 
Recall that there is a one-one correspondence
$$
G\backslash \mcal Y_n\times \mcal Y_n\times (V_n^*\setminus \{0\})\longleftrightarrow P_n\backslash \mcal Y_n\times \mcal Y_n,
$$
There is an algebra isomorphism
$$
\mbb C_{G}(\mcal Y_n\times \mcal Y_n\times (V_n^*\setminus \{0\})\cong \mbb C_{P_n}(\mcal Y_n\times \mcal Y_n).
$$
Moreover, let $\mbb C[\mcal Y_n]$ be the linear space spanned by $e_F$. 
The $P_n$-action on $\mcal Y_n$ induces a $P_n$-module structure on $\mbb C[\mcal Y_n]$. 

\begin{prop}\label{first decom}
    There is an algebra isomorphism:
    $$
\mbb C_{P_n}(\mcal Y_n\times \mcal Y_n)\cong \End_{P_n}(\mbb C[\mcal Y_n]).
    $$
    Moreover, this induces an algebra isomorphism
\begin{align*}
    \mcal E_n\cong \mcal H_n\oplus \End_{P_n}(\mbb C[\mcal Y_n]).
\end{align*}    
\end{prop}
\begin{proof}
    For any $f\in \mbb C_{P_n}(\mcal Y_n\times \mcal Y_n)$, 
    we define the image $T_f$ of $f$ by 
    $$
    T_f(e_F)=\sum_{F'\in \mcal Y_n}f(F', F)e_{F'}.
    $$
    It is clear that this defines a bijection between $\mbb C_{P_n}(\mcal Y_n\times \mcal Y_n)$ and $\End_{P_n}(\mbb C[\mcal Y_n])$.
    Take any $f, g \in \mbb C_{P_n}(\mcal Y_n\times \mcal Y_n)$, we have
    \begin{align*}
        T_{f\ast g}(e_F)&=\sum_{F'\in \mcal Y_n}f\ast g(F', F)e_{F'}\\
        &=\sum_{F'\in \mcal Y_n}\sum_{F''\in \mcal Y_n}f(F', F'')g(F'', F)e_{F'}\\
        &=T_f\circ T_g(e_F).
    \end{align*}
    Thus we construct an algebra isomorphism as desired and \ref{first decom} follows.
\end{proof}


Fix a basis $e_1,\cdots e_n$ of $V_n$, let $\xi_i$ be the dual basis and $H=\ker \xi_n$. 
Then we have $V_n=H\oplus \mbb F_q e_n$. Moreover, the stabilizer of $\xi_n$, denoted by $P_n$ can be described as
$$
P_n=\left\{ 
\begin{bmatrix}
    A& b\\
    0& 1
\end{bmatrix}
\middle | A\in GL(H), b\in H\right\}=GL(H)\ltimes H.
$$
For any flag $F\in \mcal Y_n$, we define
$$
j(F)=\min \{i\mid F_i\cap H\neq F_i\}
$$
and for each integer $1\leq l\leq n$
$$
\mcal Y_n^{(l)}=\{F\in \mcal Y_n\mid j(F)=l\}.
$$
Then we obtain a decomposition of $\mcal Y_n$:
$$
\mcal Y_n=\bigsqcup_{l=1}^{n}\mcal Y_n^{(l)}.
$$

Let $\mcal Y_{n-1}(H)$ be the complete flag variety of $H$.
For any fixed integer $l$ and $F\in \mcal Y_n^{(l)}$, 
we can obtain a complete flag $J$ in $\mcal Y_{n-1}(H)$ from $F$ as follows.
For any $1\leq i\leq n-1$, we define
$$
J_i=
\begin{cases}
    F_i,& \text{ if } 1\leq i<l,\\
    F_{i+1}\cap H, & \text{ if } l\leq i\leq n-1.
\end{cases}
$$
Conversely, for any complete flag $J$ in $\mcal Y_{n-1}(H)$, we can recover a complete flag in $\mcal Y_n^{(l)}$ as follows.
We choose $x+e_n\in V_n$ where $x\in H$, then for any $1\leq a\leq n$ we define a flag $F(J,l, x)$ as follows.
$$
F(J,l, x)_a=
\begin{cases}
  J_a ,& \text{ if } a < l,\\
   J_{a-1}\oplus \mbb F_q(e_n+x) ,&\text{ if } a\geq l.
\end{cases}
$$
It is clear that $F(J,l, x)\in \mcal Y_n^{(l)}$.
If we choose another $x'+e_n\in V_n$ with $x'\in H$ 
such that $F(J,l, x)=F(J,l, x')$, then we have $x-x'\in H\cap F(J,l, x)_l=J_{l-1}$.
Thus we have the following one-one correspondence:
$$
\mcal Y_n^{(l)}\longleftrightarrow \{(J, l, \bar{x})\mid J\in \mcal Y_{n-1}(H), \bar{x}\in H/J_{l-1}\}.
$$
\begin{lem}
    For each $l$, we have 
    $$\mcal Y_n^{(l)}=\bigsqcup_{J\in \mcal Y_{n-1}(H)}H/J_{l-1}.$$
\end{lem}
This description gives an explicit formula for the $P_n$-action on $\mcal Y_n$.
For any $(A, b)\in P_n$, $(A,b)\cdot F(J,l, x)=F(AJ,l, Ax+b)$.

For any element $X$ in $\mbb C[\mcal Y_n]$, it can be written as
$$
X=\sum_{F\in \mcal Y_n}a(F)e_F,
$$
where $a(F)$ can be seen as a $\mbb C$-valued function on $\mcal Y_n$. 
With the above decomposition, we have
$$
X=\sum_{\substack{1\leq l\leq n\\J\in \mcal Y_{n-1}(H)}}\sum_{x\in H/J_{l-1}}a(F(J, l, x))e_{F(J,l, x)}.
$$

For any fixed integer $l$ and flag $J\in \mcal Y_{n-1}(H)$, functions $a(F(J,l, x))$ can be seen as functions on $H/J_{l-1}$, 
and we simply denote $a(F(J,l, x))$ by $a(x)$. Recall the nontrivial additive character $\psi:\mbb F_q\to \mbb C^{\times}$. 
Apply the Fourier transform to $a(F(J, l, x))$, we have $\mcal F_{J,l}(a)(\eta)=q^{-(n-l)/2}\sum_{x\in H/J_{l-1}}\psi(\eta(x))a(x)$ for each $\eta\in (H/J_{l-1})^{*}$.
Then we have 
$$
a(x)=q^{-(n-l)/2}\sum_{\eta\in (H/J_{l-1})^{*}}\psi(-\eta(x))\mcal F_{J, l}(a)(\eta).
$$
Thus we construct a new basis of $\mbb {C}[H/J_{l-1}]$
$$
u^{(l)}_{J, \eta}=q^{-(n-l)/2}\sum_{x\in H/J_{l-1}}\psi(-\eta(x))e_{F(J,l, x)}.
$$
Let $<, >$ be the standard Hermitian form. 
With this form, we have $u^{(l)}_{J, \eta}$ is orthogonal basis.
\subsection{The first isomorphism}
Consider the $P_n$-action on the Fourier basis, 
we have 
\begin{align}\label{pingyi action}
    (id_{H}, b)\cdot u^{(l)}_{J, \eta}&= q^{-(n-l)/2}\sum_{x\in H/J_{l-1}}\psi(-\eta(x))e_{F(J,l, x+b)}\notag\\
    &= q^{-(n-l)/2}\sum_{y\in H/J_{l-1}}\psi(-\eta(y-b))e_{F(J,l, y)}\notag\\
    &=\psi(\eta(b)) q^{-(n-l)/2}\sum_{y\in H/J_{l-1}}\psi(-\eta(y))e_{F(J,l, y)}\notag\\
      &= \psi(\eta(b)) u^{(l)}_{J, \eta}
\end{align}
and 
\begin{align}\label{levi-action}
    (A, 0)\cdot u^{(l)}_{J, \eta}&= q^{-(n-l)/2}\sum_{x\in H/J_{l-1}}\psi(-\eta(x))e_{F(AJ, l, Ax)}\notag\\
    &= q^{-(n-l)/2}\sum_{y\in H/(AJ)_{l-1}}\psi(-\eta(A^{-1}y))e_{F(AJ,l, y)}\notag\\
    &=  u^{(l)}_{AJ, A\cdot \eta}.
\end{align}
Therefore, we obtain a decomposition of $\mbb C[\mcal Y_n]$:
$$
\mbb C[\mcal Y_n]=\oplus_{\eta\in H^*}C[\mcal Y_n]_{\eta},
$$
where $C[\mcal Y_n]_{\eta}$ is the subspaces spanned by 
$$\left\{u^{(l)}_{J, \eta}\middle | J\in \mcal Y_{n-1}(H), 1\leq l\leq n, \eta(J_{l-1})=0\right\}.$$
Equivalently, $C[\mcal Y_n]_{\eta}=\{w\in C[\mcal Y_n]\mid (id_{H}, b)\cdot w=\psi(\eta(b))w\quad  \forall b\in H \}$.
Moreover, we have 
$$(id_H,b)\cdot C[\mcal Y_n]_{\eta}=C[\mcal Y_n]_{\eta}
\quad (A, 0)\cdot C[\mcal Y_n]_{\eta}=C[\mcal Y_n]_{A\cdot \eta}.$$

For any $T\in \End_{P_n}(\mbb C[\mcal Y_n])$, we have
$T(C[\mcal Y_n]_{\eta})\subseteq C[\mcal Y_n]_{\eta}$ by \eqref{pingyi action}. 
We therefore define $T_{\eta}=T|_{C[\mcal Y_n]_{\eta}}$.

Since $T\circ (A, 0)=(A, 0)\circ T$, we have $T_{A\cdot \eta}=(A, 0)\circ T_{\eta}\circ (A^{-1}, 0)$.
Recall that $GL(H)$-action on $H^*$ only has two orbits: $\{0\}$ and $H^*\setminus\{0\}$, we choose a representative $\eta_0$ 
of the second orbit and its stabilizer $S=Stab_{GL(H)}(\eta_0)$. Then we have
$$
\End_{P_n}(\mbb C[\mcal Y_{n}])\cong \End_{GL(H)}(\mbb C[\mcal Y_{n}]_{0})\oplus \End_{S}(\mbb C[\mcal Y_{n}]_{\eta_0}).
$$
As we have fixed in the start of 2.2, the space $V$ has the standard basis $e_1, \cdots, e_n$, 
we now choose $\eta_0$ such that $\eta_0$ is the dual basis element corresponding to $e_{n-1}$. 
Take $H'=\ker \eta_0$, we have
$$
S=\left\{
\begin{pmatrix}
    A'& b'\\
    0& 1
\end{pmatrix}\middle | A'\in GL(H'), b'\in H' \right\}=GL(H')\ltimes H'=P_{n-1}.
$$
Thus
$$
\End_{P_n}(\mbb C[\mcal Y_{n}])\cong \End_{GL(H)}(\mbb C[\mcal Y_{n}]_{0})\oplus \End_{P_{n-1}}(\mbb C[\mcal Y_{n}]_{\eta_0}).
$$
This decomposition leads us to the following proposition.
\begin{prop}\label{fourier iso vect}
    For any $\mbf a=(a_1,\cdots, a_n)\in \mbb N^n$, 
    define 
    $$
    W_n(\mbf a)=\oplus_{l=1}^n\mbb C[\mcal Y_n^{(l)}]^{\oplus a_l}\quad D_n(\mbf a)=\End_{P_n}( W_n(\mbf a)),
    $$
    where we set $D_0(\mbf a)=0$.
    Then we have the following isomorphism.
    $$
    D_{n}(a_1,\cdots, a_n)\cong \mrm {Mat}_{a_1+\cdots +a_n}(\mcal H_{n-1})\oplus D_{n-1}(a'_1\cdots a'_{n-1}),
    $$
    where $a'_t=a_1+\cdots +a_t$ for any $1\leq t\leq n$.
\end{prop}
\begin{proof}
    We do the mathematical induction on $n$.

    For $n=1$, we have
    $$
    D_{1}(a_1)\cong \mrm {Mat}_{a_1}(\mbb C)\cong \mrm {Mat}_{a_1}(\mcal H_{0}).
    $$
    Assume that the identity holds for $n-1$. 
    
    By the discussion before the proposition, we can choose the representative $\eta_0$
    such that the space $W_n(\mbf a)$ has a decomposition
    $$
    W_n(\mbf a)=\oplus_{\eta\in H*}W_{\eta}.
    $$
    Moreover we have 
    $$
    D_n(a_1,\cdots a_n)\cong \End_{GL(H)}(W_{0})\oplus \End_{P_{n-1}}(W_{\eta_0}).
    $$
    We first investigate $\End_{GL(H)}(W_0)$.
    By the definition, the space $W_0$ has the basis 
    $$
    \{u_{J, 0}^{(l, r)}\mid J\in \mcal Y_{n-1}(H), 1\leq l\leq n, 1\leq r\leq a_{l}\}.
    $$
    Thus 
    $$
    W_0\cong \mbb C[Y_{n-1}(H)]^{\oplus a_1+\cdots a_n}.
    $$
    We have seen that $\End_{GL(H)}(\mbb C[Y_{n-1}(H)])\cong\mbb C_{GL(H)}(Y_{n-1}(H)\times Y_{n-1}(H)) \cong \mcal H_{n-1}$, 
    so we have
    $$
    \End_{GL(H)}(W_0)\cong \mrm{Mat}_{a_1+\cdots a_n}(\mcal H_{n-1}).
    $$
    We now deal with $\End_{P_{n-1}}(W_{\eta_0})$.
    Let $H'=\ker (\eta_0)$, for any $J\in \mcal Y_{n-1}(H)$, define
    $$
    j(J)=\min_{1\leq a\leq n-1}\{a\mid J_a \nsubseteq H' \}.
    $$
    For a fixed $J$ with $j(J)=t$, we have $u^{(l)}_{J, \eta_0}\in W_{\eta_0}$ if and only if $\eta_0(J_{l-1})=0$, 
    which means $J_{l-1}\subseteq H'$. Then we have $u^{(l)}_{J, \eta_0}\in W_{\eta_0}$ if and only if $l\leq t$.
    
    Therefore, $W_{\eta_0}$ has basis
    $$
    \left\{u^{(l,r)}_{J, \eta_0}\middle | J\in \mcal Y_{n-1}(H), 1\leq l\leq j(J), 1\leq r\leq a_l \right \}.
    $$
    
    On the other hand, by the decomposition
    $$
    \mcal Y_{n-1}(H)=\bigsqcup_{t=1}^{n-1}\mcal Y_{n-1}^{(t)}(H),
    $$
    where 
    $$
    \mcal Y_{n-1}^{(t)}(H)=\{J\in \mcal Y_{n-1}(H)\mid j(J)=t\},
    $$
    we have the decomposition of $\mbb C[\mcal Y_{n-1}(H)]$:
    $$
    \mbb C[\mcal Y_{n-1}(H)]=\oplus_{t=1}^{n-1}\mbb C[\mcal Y_{n-1}^{(t)}(H)].
    $$
    Thus we  have 
    $$
    W_{\eta_0}\cong \bigoplus_{t=1}^{n-1}\mbb C[\mcal Y_{n-1}^{(t)}(H)]^{\oplus a'_t}=W_{n-1}(a'_1, \cdots, a'_{n-1}),
    $$
    where $a'_t=\sum _{i=1}^{t}a_i$. 
    Finally, we have
    $$
    D_{n}(a_1,\cdots, a_n)=\mrm {Mat}_{a_1+\cdots +a_n}(\mcal H_{n-1})\oplus D_{n-1}(a'_1\cdots a'_{n-1}),
    $$
\end{proof}

Now we choose $\mbf a=(1,\cdots, 1)$, then $W_n(\mbf a)=\mbb C[\mcal Y_n]$ and we have the following isomorphism of linear spaces:
\begin{align}\label{total decom}
    \End_{P_n}(\mbb C[\mcal Y_n])\cong \bigoplus_{k=0}^{n-1}\mathrm{Mat}_{\binom{n}{k}}(\mcal H_{k}). 
\end{align}

This isomorphism leads to the following theorem.
\begin{thm}\label{fourier iso}
    We have the following algebra isomorphism:
    $$
    \Gamma_n:\mcal {MH}_{n}\to \bigoplus_{k=0}^{n}\mathrm{Mat}_{\binom{n}{k}}(\mcal H_{k}).
    $$
\end{thm}
\begin{proof}
    By Proposition \ref {first fourier} and Proposition \ref{first decom}, 
    we already obtained the algebra isomorphism
    $$
    \mcal {MH}_n\cong \mcal H_n\oplus \End_{P_n}(\mbb C[\mcal Y_n]).
    $$
    The remaining part is to prove \eqref{total decom} is an algebra isomorphism.

    We have the isomorphism of linear spaces:
    $$
    \End_{P_n}(\mbb C[\mcal Y_{n}])\cong \End_{GL(H)}(\mbb C[\mcal Y_{n}]_{0})\oplus \End_{P_{n-1}}(\mbb C[\mcal Y_{n}]_{\eta_0}).
    $$
    Then for any $T\in \End_{P_n}(\mbb C[\mcal Y_n])$, the image is $(T_0, T_{\eta_0})$.
    Since for each $\eta\in H^*$, $$T(C[\mcal Y_{n}]_{\eta})\subseteq C[\mcal Y_{n}]_{\eta},$$ 
    it is straightforward to check that this is an algebra homomorphism. 

    Next, for 
    $$
    \End_{GL(H)}(\mbb C[\mcal Y_{n}]_{0})\cong\End_{GL(H)}(\mbb C[\mcal Y_{n-1}(H)]^{\oplus n})\cong \mrm Mat_{n}(\mcal H_{n-1}),
    $$
    let $\phi:\mbb C[\mcal Y_{n}]_{0}\to \mbb C[\mcal Y_{n-1}(H)]^{\oplus n}$ be the isomorphism, 
    then we have the isomorphism
    $$
    \End_{GL(H)}(\mbb C[\mcal Y_{n}]_{0})\to \End_{GL(H)}(\mbb C[\mcal Y_{n-1}(H)]^{\oplus n}), \quad T\mapsto \phi T\phi^{-1},
    $$
    which is clearly an algebra homomorphism.
    
    For the second isomorphism, let $\iota_i:\mbb C[\mcal Y_{n-1}(H)\to \mbb C[\mcal Y_{n-1}(H)^{\oplus n}$ be the inclusion of $i$-th component and
    $p_j: \mbb C[\mcal Y_{n-1}(H)^{\oplus n}\to \mbb C[\mcal Y_{n-1}(H)$ be the projection to the $j$-th component.
    For any $T\in \End_{GL(H)}(\mbb C[\mcal Y_{n-1}(H)^{\oplus n})$, we have the decomposition $T=\oplus T_{ij}$, where $T_{ij}=p_i\circ T\circ \iota_j$.
    Then the algebra isomorphism $\End_{GL(H)}(\mbb C[\mcal Y_{n-1}(H)])\cong \mcal {H}_{n-1}$ shows the image of $T$ is the matrix $A_T=(T_{ij})_{1\leq i, j\leq n}$.

    Take $T, S\in \End_{GL(H)}(\mbb C[\mcal Y_{n-1}(H)]^{\oplus n})$, we have
    \begin{align*}
       (T\circ S)_{ik}&=p_{i}T\circ S\iota_k\\
                    &=\sum_{j=1}^n p_{i}T\iota_j\circ p_{j} S\iota_k\\
                    &=\sum_{j=1}^n T_{ij}\circ S_{jk}.
    \end{align*}
    Thus we have the second isomorphism is an algebra isomorphism.
    
    Finally 
    $$
    \End_{P_{n-1}}(\mbb C[\mcal Y_{n}]_{\eta_0})\cong D_{n-1}(1,2,\cdots, n-1)
    $$
    is an algebra isomorphism follows from the similar argument for 
    $$ \End_{GL(H)}(\mbb C[\mcal Y_{n}]_{0})\cong\End_{GL(H)}(\mbb C[\mcal Y_{n-1}(H)^{\oplus n}).$$
    
\end{proof}
\begin{rem}
    This isomorphism is also obtained in \cite[Theorem 3.14]{CLWY26} by algebraic methods. 
\end{rem}
\subsection{Generators}
Recall the generic presentation of mirabolic Hecke algebra.
 \begin{Def}
		The mirabolic Hecke algebra $\MH$ is an associative $\mathbb{C}(v)$-algebra with generators $\{T_i\ |\ i=0, \cdots, n-1\}$ and the following relations.
		\begin{align*}
			T^2_0&=(v^2-2)T_0+(v^2-1);\\
			T^2_i&=(v^2-1)T_i+v^{2} \quad i\geq 1;\\
			T_i T_{i+1}T_i&=T_{i+1}T_{i}T_{i+1} \quad i\geq 1;\\
			T_0T_{1}T_0T_1&=(v^{2}-1)(T_{1}T_{0}T_{1}+T_1T_0)-T_0T_1T_0;\\
			T_1T_{0}T_1T_0&=(v^{2}-1)(T_{1}T_{0}T_{1}+T_0T_1)-T_0T_1T_0;\\
			T_i T_{j}&=T_{j}T_{i} \quad |i-j|\geq 2.
		\end{align*}
	\end{Def}
    In the following calculations, we consider the specialization at $v=\sqrt{q}$.

    For $F, F'\in \mcal Y_n$, we use $F\sim_{i} F'$ to denote that $F$ and $F'$ satisfy 
    $F_i\neq F_i'$ and $F_j=F_j'$ for any $j\neq i$. In \cite[Theorem 3.6]{R14}, the generators can be interpreted as follows:
    $$
    T_0(F, F', v)=
    \begin{cases}
    1& F=F', v\in F_1\setminus \{0\},\\
    0& \text{ otherwise}.
    \end{cases}
    $$
    $$
    T_i(F, F', v)=
    \begin{cases}
    1& F\sim_{i} F',v=0,\\
    0& \text{ otherwise}.
    \end{cases}
    $$
    Thus, we can apply the $\mcal F_n$ to these generators.

    For $T_0$, we have
    \begin{align*}
        \mcal F_n(T_0)(F, F', \xi)&=\sum_{u\in V_n}\psi(\xi(u))T_0(F, F', u)\\
        &=
        \delta_{F, F'}
        \sum_{u\in F_1\setminus \{0\}}\psi(\xi(u))\\
        &=
        \begin{cases}
       q-1 & F=F'\text{ and }\xi|_{F_1}=0,\\
       -1 & F=F'\text{ and }\xi|_{F_1}\neq 0,\\
        0 & \text{ otherwise}.
        \end{cases}
    \end{align*}
    For $T_i$, we have
        \begin{align*}
        \mcal F_n(T_i)(F, F', \xi)&=\sum_{u\in V_n}\psi(\xi(u))T_i(F, F', u)\\
        &=\psi(\xi(0))T_i(F, F', 0)\\
        &=T_i(F, F', 0).
    \end{align*}

    We have the following lemma.
    \begin{lem}\label{generator-0}
        We have the following results.
        \begin{align*}
            \mathcal{F}_n(T_i)\cdot u_{J, \eta}^{(l)}=
            \begin{cases}
           \sum_{J'\sim_i J}   u_{J', \eta}^{(l)}   & \text{ if } l> i+1, \\
            \sum_{J'\sim_{i-1} J}   u_{J', \eta}^{(l)}   & \text{ if } l<i,\\
             (q-1)u_{J, \eta}^{(i)}+q^{1/2}u_{J, \eta}^{(i+1)}   & \text{ if } l=i \text{ and } \eta(J_i)=0,\\
            -u_{J, \eta}^{(i)}    & \text{ if } l=i \text{ and }\eta(J_i)\neq 0,\\
             q^{1/2}u_{J, \eta}^{(i)}   & \text{ if } l=i+1.\\
            \end{cases}
        \end{align*}
    \end{lem}
    \begin{proof}
        By the discussion before the lemma, we have
        \begin{align}\label{image of fourier}
             \mathcal{F}_n(T_i)\cdot u_{J, \eta}^{(l)}&=q^{-(n-l)/2}\sum_{x\in H/J_{l-1}}\psi(-\eta(x)) \mathcal{F}_n(T_i)\cdot e_{F(J,l, x)}\notag\\
             &=q^{-(n-l)/2}\sum_{x\in H/J_{l-1}}\psi(-\eta(x))\sum_{F'\sim_i F(J,l, x)}e_{F'}.
        \end{align}

        For $l>i+1$, we have
        $$
        F'_{i-1}=J_{i-1}=F_{i-1},\quad  F'_i=J'_i\neq F_i,\quad F'_{i+1}=J'_{i+1}=F_{i+1}. 
        $$
        Thus 
        \begin{align*}
            \eqref{image of fourier}&=\sum_{J'\sim_i J}q^{-(n-l)/2}\sum_{x\in H/J_{l-1}}\psi(-\eta(x))e_{F(J', x)}\\
            &=\sum_{J'\sim_i J} u_{J',\eta}^{(l)}.
        \end{align*}

        For $l<i$, we have
        $$
        F'_{i-1}=J_{i-2}\oplus \mbb F_q(e_n+x),\quad  F'_i=J'_{i-1}\oplus \mbb F_q(e_n+x),\quad F'_{i+1}=J_{i}\oplus \mbb F_q(e_n+x), x\in H/J_{l-1}.
        $$
        This shows $e_n+x\in F_i'$ and $F'_i\neq F_i$ is equivalent to $J'_{i-1}\neq J_{i-1}$.
        Thus
        \begin{align*}
            \eqref{image of fourier}&=\sum_{J'\sim_{i-1} J}q^{-(n-l)/2}\sum_{x\in H/J_{l-1}}\psi(-\eta(x))e_{F(J', x)}\\
            &=\sum_{J'\sim_{i-1} J} u_{J',\eta}^{(l)}.
        \end{align*}

        For $l=i$, we have $F_i\nsubseteq H$, and 
        $$
        F'_{i-1}=J_{i-1}=F_{i-1},\quad F'_{i+1}=J_{i}\oplus \mbb F_q(e_n+x)=F_{i+1}, x\in H/J_{i-1}. 
        $$
        Thus $J'=J$ and there are two choices of $F'_i$: $(a)\,  F'_i\subseteq H $ and $(b)\,  F'_i\nsubseteq H $.
        
        For $(a)$, we have $F'_i\subset F'_{i+1}\cap H=J_{i}$, thus $F'_i=J_i$, which means $j(F')=i+1$.
        Let $\pi: H/J_{i-1}\to H/J_i$ be the natural projection, we have 
        $$
        F'_{i+1}=J_{i}\oplus \mbb F_q(e_n+\pi(x)).
        $$
        For $(b)$, we have $F'_i=J_{i-1}\oplus \mbb F_q(e_n+x+y)$, where $y\in J_i/J_{i-1}\setminus \{0\}$.

        Therefore, we have
        \begin{align*}
            \eqref{image of fourier}=&q^{-(n-i)/2}\sum_{x\in H/J_{l-1}}\psi(-\eta(x))\sum_{y}e_{F(J,i, x+y)}\\
            &+q^{-(n-i)/2}\sum_{x\in H/J_{l-1}}\psi(-\eta(x))e_{F(J, i+1, \pi(x))}\\
            =&q^{-(n-i)/2}\sum_y\sum_{z\in H/J_{l-1}}\psi(-\eta(z-y))e_{F(J, i, z)}\\
            &+q^{-(n-i)/2}\sum_{y\in H/J_{l}}(\sum_{x\in \pi^{-1}(y)}\psi(-\eta(x)))e_{F(J, i+1, y)}\\
            =&q^{-(n-i)/2}\sum_y\psi(\eta(y))\sum_{z\in H/J_{l-1}}\psi(-\eta(z))e_{F(J, i,  z)}\\
            &+q^{-(n-i)/2}\sum_{y\in H/J_{l}}(\sum_{x\in \pi^{-1}(y)}\psi(-\eta(x)))e_{F(J, i+1, y)}\\
            =&\begin{cases}
                (q-1)u_{J, \eta}^{(i)}+q^{1/2}u_{J, \eta}^{(i+1)}& \eta(J_i)=0,\\
                -u_{J, \eta}^{(i)} &  \eta(J_i)\neq 0.
            \end{cases}
        \end{align*}
            
        For $l=i+1$, we have we have $F_i\subseteq H$, and 
        $$
        F'_{i-1}=J_{i-1}=F_{i-1},\quad F'_{i+1}=J_{i}\oplus \mbb F_q(e_n+x)=F_{i+1}, x\in H/J_{i}. 
        $$
        Then we obtain $J'=J$, $F'_i\nsubseteq H$ and $j(F')=i$, which induces
        $$
        F'_i=J_{i-1}\oplus \mbb F_q(e_n+y),  \quad  F'_{i+1}=J_{i}\oplus \mbb F_q(e_n+y), y\in  H/J_{i-1}.
        $$
        So we have $\pi(y)=x$. 
        Thus 
         \begin{align*}
            \eqref{image of fourier}=&q^{-(n-i-1)/2}\sum_{x\in H/J_{l-1}}\psi(-\eta(x))\sum_{\substack{y\in H/J_{i-1}\\ \pi(y)=x}}e_{F(J, i, y)}\\
           =& q^{-(n-i-1)/2}\sum_{x\in H/J_{l-1}}\sum_{\substack{y\in H/J_{i-1}\\ \pi(y)=x}}\psi(-\eta(y))e_{F(J, i y)}\\
           =&q^{1/2}u_{J, \eta}^{(i)}
        \end{align*}
    \end{proof}
    
    We now compute the images of the generators under the isomorphism $\Gamma_{n}$.

    Fix $0\le k\le n$ and put $d=n-k$.
    For $d>0$, Proposition \ref{fourier iso vect} making a flag in $\mcal Y_n$ to a flag in $\mcal Y_k$
    by choosing non-zero linear functions $\xi_n,\cdots \xi_{k+1}$  
    which decided a sequence
    $$
        \mathbf{j}=(j_1,\cdots,j_d),
        \quad
        1\le j_1\le\cdots\le j_d\le k+1,
    $$
    where $j_r$ record when the complete flag appearing at the $r$-th step leave the hyperplane determined by $\xi_{n-r+1}$. 

    Thus columns and rows in $\mathrm{Mat}_{\binom{n}{k}}(\mcal H_{k})$ are labeled by a pair of such sequences.
    Define
    $$
    D(\mathbf{j})=\{j_1,j_2+1,\cdots,j_d+d-1\}\subseteq \{1, \cdots, n\}.
    $$
    and 
    $I(\mbf j)=\{1,\cdots, n\}\setminus D(\mathbf{j})$.
    Conversely, if
    $I=\{i_1<i_2< \cdots<i_k\}$, we take
    $$D= \{1, \cdots, n\}\setminus I=\{d_1<\cdots<d_d\}$$, the associated sequence is given by
    $$
    j_r=d_r-r+1
    \quad 1\le r\le d.
    $$
    Let
    $$
    I_{n, k}=\{I=\{i_1<i_2< \cdots<i_k\}\subset \{1,\cdots n\}\},
    $$
    the basis of $\mathrm{Mat}_{\binom{n}{k}}(\mcal H_{k})$ is denoted by $e_{I, J}$, $I,J\in  I_{n, k}$ and 
    we use $e_{I}$ to denote the vector $(0,\cdots, id_{\mcal H_k},\cdots, 0)$.
    
    Define 
    $$
    p_{j, k}=\sum_{\substack{I\in I_{n,  k}\\I\cap \{1,\cdots, j\}=\emptyset}}E_{I, I}
    $$
    and 
    $$
    p_j=\bigoplus_{k=0}^np_{j, k}, 
    $$
    where $E_{I, I}$ is the matrix in $\mrm {Mat}_{\binom{n}{k}}(\mcal H_k)$ 
    that only $(I, I)$-position is $id_{\mcal H_k}$ and other position is zero.
    
    \begin{prop}\label{generators-1}
        We have the following results
        $$
        \Gamma_n(T_0)=q(1-p_1)-1.
        $$
        and for $1\leq i\leq n-1$
        \begin{align*}
            \Gamma_n(T_i)(e_I)=
            \begin{cases}
           e_IT_a   & \text{ if } i, i+1\in I, a=|I\cap \{1, \cdots, i\}|, \\
            -e_I   & \text{ if } i, i+1\notin I,\\
             q^{1/2}e_{s_iI}   & \text{ if } i\in I, i+1\notin I,\\
            (q-1)e_I+ q^{1/2}e_{s_iI}   & \text{ if } i\notin I, i+1\in I,
            \end{cases}
        \end{align*}
        where $T_a$ are the generators of $\mcal H_k$ and $s_i$ is the simple reflection in the symmetric group $S_n$. 
    \end{prop}
    \begin{proof}
        For $T_0$, we have seen that 
        $$
        \mcal F_n(T_0)(F, F', \xi)=\delta_{F, F'}\sum_{u\in F_1\setminus \{0\}}\psi(-\xi(u)).
        $$
        If $\xi=0$, we have $ \mcal F_n(T_0)(F, F', \xi)=(q-1)\delta_{F, F'}=(q-1)id_{\mcal H_n}$.
        If $\xi \neq 0$, then $\mcal F_n(T_0)\in \End_{P_n}(\mbb C[\mcal Y_n])$, thus we consider
        \begin{align}\label{T0-image-fourier}
            \mcal F_n(T_0)(u_{J, \eta}^{(l)})=&q^{-(n-l)/2}\sum_{x\in H/J_{l-1}}\psi(-\eta(x))\sum_{F'\in \mcal{Y_n}} \mcal F_n(T_0)(F', F(J,l, x))e_{F(J,l, x)}\notag \\
            =&q^{-(n-l)/2}\sum_{x\in H/J_{l-1}}\psi(-\eta(x))\sum_{F'\in \mcal{Y_n}} \mcal F_n(T_0)(F', F(J,l, x))e_{F(J,l, x)}\notag\\
            =&q^{-(n-l)/2}\sum_{x\in H/J_{l-1}}\psi(-\eta(x))\sum_{u\in F_1\setminus \{0\}}\psi(-\xi(u))e_{F(J,l, x)}
        \end{align}

        If $l>1$, we have 
        $F_1=J_1$ and $\xi(J_1)=\xi(F_1)=0$. Then we have
        \begin{align*}
            \eqref{T0-image-fourier}=(q-1)q^{-(n-l)/2}\sum_{x\in H/J_{l-1}}\psi(-\eta(x))e_{F(J,l, x)}=(q-1)u_{J, \eta}^{(l)}.
        \end{align*}

        If $l=1$, we have $\xi(F_1)\neq 0$. Thus
          \begin{align*}
            \eqref{T0-image-fourier}=-q^{-(n-l)/2}\sum_{x\in H/J_{l-1}}\psi(-\eta(x))e_{F(J,l, x)}=-u_{J, \eta}^{(l)}.
        \end{align*}
        Denote $l=j(F)$, define 
        $$
        \lambda_{l}=
         \begin{cases}
             q-1& l>1\\
             -1 &l=1,
         \end{cases}
        $$
        then we have 
        $$
         \mcal F_n(T_0)|_{\mbb C[\mcal Y_n^{(l)}]}=\lambda_{l}id_{\mbb C[\mcal Y_n^{(l)}]}.
        $$
        This step amounts to a change of basis.
        Thus we have
        $$
        \Gamma_n(T_0)=(q-1)-qp_1=q(1-p_1)-1.
        $$

        Next, we compute the $\Gamma_n(T_i)$. 
        Let $\mbf j$ be the corresponding sequence to $I$, 
        and in $s$-th step, with $s<d$, the corresponding Fourier basis $u_{J^{(s)},\xi_{n-s}}^{(j_s)}$. 
        At the last step, we take the Fourier basis $u_{J^{(d)},0}^{j_d}$. 
        
        If $i, i+1\in I$, then we have $j_l\neq i-l+1, i+1-l+1$ for each $1\leq l\leq d$. 
        Lemma \ref{generator-0} shows that for $j_l>i-l+1$, 
        $$
        \Gamma_n(T_i)\cdot u_{J^{(l)},\xi_{n-l}}^{(j_l)}=T_i\cdot u_{J^{(l)},\xi_{n-l}}^{(j_l)}.
        $$
        And for the first $j_l<i-l+1$, we have  
        $$
        \Gamma_n(T_i)\cdot u_{J^{(l)},\xi_{n-l}}^{(j_l)}=T_{i-1}\cdot u_{J^{(l)},\xi_{n-l}}^{(j_l)}.
        $$
        Then the next $j_s<i-l+1$ makes $\Gamma_n(T_i)=T_{i-2}$. So we count the number of $l$ such that $j_l<i-l+1$, which equals to
         $$
         i-|I\cap \{1, \cdots, i\}|=i-a.
         $$
        So we have $\Gamma_n(T_i)(e_I)=e_IT_a$ when $i, i+1\in I$.

        If $i, i+1\notin I$, then there exist $1\le s< d$ such that $j_s=i-s+1$ and $j_{s+1}=i+1-(s+1)+1$.
        Thus we have $j_s=j_{s+1}$. 
        For $J^{(s)}$, we have
        $$
        \Gamma_n(T_i)\cdot u_{J^{(s)},\xi_{n-s}}^{(j_s)}=T_{j_s}\cdot  u_{J^{(s)},\xi_{n-s}}^{(j_s)}.
        $$
        Since $j_s=j_{s+1}$, we have $\xi_{n-s}(J^{(s)}_{j_s})\neq 0$, we have $T_{j_s}\cdot  u_{J^{(s)},\xi_{n-s}}^{(j_s)}=-u_{J^{(s)},\xi_{n-s}}^{(j_s)}$.
        Thus $\Gamma_n(T_i)(e_I)=-e_I$.

        If $i\in I$ and $i+1\notin I$ then there exist $1\le s\leq d$ such that $j_s=i+1-s+1$.
        For $J^{(s)}$, we have
        $$
        \Gamma_n(T_i)\cdot u_{J^{(s)},\xi_{n-s}}^{(j_s)}=T_{j_s-1}\cdot  u_{J^{(s)},\xi_{n-s}}^{(j_s)}.
        $$
        By definition, we have $\xi_{n-s}(J^{(s)}_{j_s-1})=0$ and 
        $$
        \Gamma_n(T_i)\cdot u_{J^{(s)},\xi_{n-s}}^{(j_s)}=q^{1/2}u_{J^{(s)},\xi_{n-s}}^{(j_s-1)}.
        $$
        Thus $\Gamma_n(T_i)(e_I)=q^{1/2}e_{s_iI}$.

        If $i\notin I$ and $i+1\in I$, then there exist $1\le s\leq d$ such that $j_s=i-s+1$. 
        For $J^{(s)}$, we have
        $$
        \Gamma_n(T_i)\cdot u_{J^{(s)},\xi_{n-s}}^{(j_s)}=T_{j_s}\cdot  u_{J^{(s)},\xi_{n-s}}^{(j_s)}.
        $$
        We claim that $\xi_{n-s}(J^{(s)}_{j_s})=0$ for each $1\leq s\leq d$. For $s<d$, we have $j_{s+1}>i-s+1$, so $\xi_{n-s}(J^{(s)}_{j_s})=0$. 
        For $s=d$, we have $\xi_{n-d}(J^{(d)}_{j_s})=0$ holds. 
        Then Lemma \ref{generator-0} shows
        $$
        \Gamma_n(T_i)\cdot u_{J^{(s)},\xi_{n-s}}^{(j_s)}=(q-1)u_{J^{(s)},\xi_{n-s}}^{(j_s)}+q^{1/2}u_{J^{(s)},\xi_{n-s}}^{(j_s+1)}.
        $$
        Thus we have 
        $$
        \Gamma_n(T_i)(e_I)=(q-1)e_I+q^{1/2}e_{s_iI}.
        $$
    \end{proof}
    
    Recall that Wan introduces a new presentation of $\MH$ in \cite{W26}.
    \begin{thm}\cite[Theorem 2.8]{W26}
        	The mirabolic Hecke algebra $\MH$ is a $\mbb C$-algebra generated by
            $$
            T_1, \cdots, T_{n-1}, P_1,\cdots, P_n
            $$
            with defining relations
            \begin{align*}
			T^2_i&=(v^2-1)T_i+v^{2} \quad i\geq 1;\\
			T_i T_{i+1}T_i&=T_{i+1}T_{i}T_{i+1} \quad i\geq 1;\\
			T_i T_{j}&=T_{j}T_{i} \quad |i-j|\geq 2;\\
            P_i&=-P_{i-1}T_{i-1}^{-1}P_{i-1}\quad 2\leq i\leq n;\\
            P_i^2&=P_i\quad 1\leq i\leq n;\\ 
            P_iP_j&=P_jP_i=P_i \quad 1\leq j<i\leq n;\\
            P_iT_j&=T_jP_i\quad 1\leq i<j\leq n-1;\\
            P_iT_j&=T_jP_i=-P_i\quad 1\leq j<i\leq n, 
		\end{align*}
        where $P_1=1-v^{-2}(T_0+1)$.
    \end{thm}
    By Proposition \ref{generators-1}, we have
    $$
    \Gamma_n(P_1)=1-v^{-2}(\Gamma_n(T_0)+1)=p_1.
    $$
    Therefore, we have the following lemma.
    \begin{lem}\label{image of pj}
        We have
        $$
        \Gamma_n(P_j)=p_j
        $$
        for all $j=1,\cdots, n$.
    \end{lem}
    \begin{proof}
        We do the mathematical induction on $j$.
        For $j=1$, we have seen $ \Gamma_n(P_1)=p_1$.
        Now, suppose that for $j$, $\Gamma_n(P_j)=p_j$ holds.

        By defining relations, we have $P_{j+1}=-P_jT_j^{-1}P_j$, then
        \begin{align*}
           \Gamma_n(P_{j+1})=-p_j \Gamma_n(T_j)^{-1}p_j.
        \end{align*}

        For any $0\leq k\leq n$ and $I\in I_{n, k}$, 
        we compute $-p_j \Gamma_n(T_j)^{-1}p_j(e_I)$.
        If $I\cap \{1, \cdots ,j\}\neq \emptyset$, then $-p_j \Gamma_n(T_j)^{-1}p_j(e_I)=0$.
        So we only need to consider $I\cap \{1, \cdots ,j\}= \emptyset$.

        If $j+1\notin I$, then $-p_j \Gamma_n(T_j)^{-1}p_j(e_I)=-p_j \Gamma_n(T_j)^{-1}(e_I)$.
        Proposition \ref{generators-1} shows that $\Gamma_n(T_j)(e_I)=-e_I$, therefore $\Gamma_n(T_j)^{-1}(e_I)=-e_I$.
        Then 
        $$
        -p_j \Gamma_n(T_j)^{-1}p_j(e_I)=-p_j \Gamma_n(T_j)^{-1}(e_I)=e_I
        $$

        If $j+1\in I$, we also have $-p_j \Gamma_n(T_j)^{-1}p_j(e_I)=-p_j \Gamma_n(T_j)^{-1}(e_I)$.
        Proposition \ref{generators-1} shows that $\Gamma_n(T_j)(e_I)=(q-1)e_I+q^{1/2}e_{s_jI}$ and we have
        $(T_j)^{-1}=q^{-1}(T_j-(q-1))$, therefore we have
        $$
        \Gamma_n(T_j)^{-1}(e_I)=q^{-1}(\Gamma_n(T_j)-(q-1))(e_I)=q^{-1/2}e_{s_jI}.
        $$
        Since $j\in s_jI$, we have $-p_j \Gamma_n(T_j)^{-1}p_j(e_I)=0$.

        Therefore, we prove that 
        $$
        \Gamma_n(P_{j+1})=-p_j \Gamma_n(T_j)^{-1}p_j=p_{j+1},
        $$
        and the lemma holds.
    \end{proof}
    Thus we have the following corollary.
    \begin{cor}
    The algebra $\oplus_{k=0}^n\mrm 
    {Mat}_{\binom{n}{k}}(\mcal H_k)$ is generated by $\Gamma_n(T_i)$ and $p_j$ for $1\leq i\leq n-1$ and $1\leq j\leq n$.
    \end{cor}

    We now regard $v$ as an indeterminate and set $q=v^2$. 
    For the generic algebra $\MH=\mbb C(v)_{GL_n}(\mcal Y_n\times \mcal Y_n\times V_n)$, 
    the formulas in Proposition \ref{generators-1} define an algebra isomorphism
    $$
    \mcal{MH}_n \cong \bigoplus_{k=0}^{n}\mrm {Mat}_{\binom{n}{k}}(\mcal H_k),
    $$
    which is generic version of Theorem \ref{fourier iso}.
    Indeed, the coefficient of image of generators and defining relations are the Laurent polynomials in $v$, 
    these identities hold for every specialization and hence hold for generic $v$. 
   
\section{Thin Flag Realization of the mirabolic Hecke algebra}
\subsection{The convolution algebra on thin flag variety}
Let $V_k$ be a $k$-dimensional vector space over $\mbb F_q$ and $G_k=GL_k(\mbb F_q)$.

For fixed positive integers $n$ and $0\leq k\leq n$, 
a $n$-step thin flag in $V_k$ is a partial flag
$$
L:0\subseteq L_1\subseteq L_2\subseteq \cdots \subseteq L_n=V_k
$$
with $\dim (L_i/L_{i-1})\leq 1$.

Let $\mathcal{Z}_{n,k}$ be the set of all $n$-step thin flags in $V_k$, i.e.,  
$$
\mathcal{Z}_{n,k}=\{L=(0\subseteq L_1\subseteq \cdots \subseteq L_{n-1}\subseteq L_n=V_k)\mid \dim (L_i/L_{i-1})\leq 1\}.
$$ 
$\mcal Z_{n,k}$ admits a natural $G_k$-action and therefore $\mcal Z_{n, k}\times \mcal Z_{n, k}$ admits a diagonal $G_k$-action.

Let $\mcal M_{n, k}=\mbb C(v)_{G_k}(\mcal Z_{n, k}\times \mcal Z_{n, k})$ 
be the space of all $G_k$-invariant $\mbb C(v)$-valued functions on $\mcal Z_{n, k}\times \mcal Z_{n, k}$. 
We endow an associative $\mbb C(v)$-algebra structure on $\mcal M_{n, k}$ by defining the convolution product $\ast$:
For any $f, g\in \mcal M_{n,k}$ and $L, L'\in \mcal Z_{n, k}$
$$
f\ast g(L, L')=\sum_{L''\in \mcal Z_{n, k}}f(L, L'')g(L'', L').
$$

Since $\dim V_k=k$, only $k$ successive quotients have dimension $1$, we define a map
\begin{align*}
 J_{n, k}: \mcal Z_{n, k}&\to  I_{n, k}=\{I\subset \{1, \cdots ,n\}\mid \sharp I=k\}\\
    L&\mapsto \{i\mid \dim (L_i/L_{i-1})=1\}.
\end{align*}
For any $L\in \mcal Z_{n, k}$, the set $J_{n,  k}(L)$ is called the jump set of $L$. 
For any $I\in I_{n, k}$, we define $\mcal Z_{I}=\{L\in \mcal Z_{n, k}\mid J_{n, k}(L)=I\}$. Then we have the decomposition of $\mcal Z_{n, k}$:
$$
\mcal Z_{n, k}=\bigsqcup_{I\in I_{n, k}}\mcal Z_{I}.
$$
Since for any $I\in I_{n, k}$, the set $Z_I$ is invariant under the action of $G_k$, 
we define $\mcal M_{I, J}=\mbb C(v)_{G_k}(\mcal Z_{I}\times \mcal Z_{J})$ for any $I,J\in I_{n,k}$.
Moreover, we have
$$
\mcal M_{n, k}=\oplus_{I,J\in I_{n, k}}\mcal M_{I,J}.
$$
\subsection{The isomorphism}
Fix $I=\{i_1<i_2<\cdots <i_k\}\in I_{n, k}$. For any $L\in \mcal Z_I$, if we delete $L_i$ for all $i\notin I$, 
we obtain a complete flag in $\mcal Y_k$. Actually, these two sets are in bijection.
\begin{lem}\label{thin-complete}
    There is a $G_k$-equivariant bijection
    $$
    \mathrm{red}_I: \mcal Z_I\to \mcal Y_k\quad L\mapsto (0\subset L_{i_1}\subset L_{i_2}\subset \cdots \subset L_{i_k}) 
    $$
\end{lem}
\begin{proof}
    The $G_k$-equivariance is straightforward.

    For a complete flag $F=(0\subset F_1\subset F_2\subset \cdots F_k=V_k)\in \mcal Y_k$ and $1\leq a\leq n$
    we define
    $$
    L_a=F_{|I\cap\{1,\cdots a\}|}.
    $$
    It is clear that $\dim L_a/L_{a-1}\leq 1$ for every $1\leq a\leq n$ and $J_{n,k}(L)=I$.
    Thus $(0\subseteq L_1\subseteq\cdots L_n)\in \mcal Z_{I}$, and we obtain a map $\mcal Y_k\to \mcal Z_{I}$.
    
    For $F\in \mcal Y_k$ and its image $L$, $\dim L_{i_a}/L_{i_a-1}=1$, we have $|I\cap \{1,\cdots, i_a\}|=a$ and $L_{i_a}=F_a$.
    So $\red_I(L)=F$. On the other hand, for any $L\in \mcal Z_I$ and $\red_I(L)\in \mcal Y_k$, 
    we have $\red_I(L)_{|I\cap \{1,\cdots , a\}|}=L_{i_b}$ where $b=|I\cap \{1,\cdots a\}|$. 
    Thus we obtain a inverse of $\red_I$ and therefore $\red_I$ is bijection. 
\end{proof}

For every $I\in I_{n, k}$, we have such bijection, 
so it is natural to ask the relation between $\mcal M_{I, J}$ and $\mcal H_k$ for any $I, J\in I_{n,k}$. 
In fact, we have the following isomorphism for them as linear spaces.
\begin{lem}
    For any fixed $I, J\in I_{n, k}$, we have an isomorphism of linear spaces
    $$
    \Phi_{I, J}:\mcal H_k\to \mcal M_{I, J} 
    $$
    where
    $$
    \Phi_{I, J}(f)(L, L')=
    \begin{cases}
        f(\red_I(L), \red_{J}(L')), & L\in \mcal Z_I, L'\in \mcal Z_{J},\\
        0,& \text{ otherwise}.
    \end{cases}
    $$
    Moreover, we have
    \begin{align}\label{iso of linear space}
        \mcal M_{n, k}\cong \bigoplus_{I, J\in I_{n, k}}\mcal H_{k}.
    \end{align}
\end{lem}
\begin{proof}
    It is easy to see that $\mcal H_k$ and $\mcal M_{I, J} $ are all finite dimensional, 
    with dimension $k!$, 
    so we only need to prove that $\Phi_{I, J}$ is an injective linear map.
    
    Suppose $\Phi_{I, J}(f)=0$ for some $f\in \mcal H_k$. For any $F, F'\in \mcal Y_k$, Lemma \ref{thin-complete}
    shows that there are unique $L\in \mcal Z_I$ and $L'\in \mcal Z_{J}$ such that
    $$
    \red_I(L)=F, \quad \red_{J}(L')=F'.
    $$
    Then 
    \begin{align*}
        0=\Phi_{I,J}(f)(L, L')=f(\red_I(L), \red_{J}(L'))=f(F, F').
    \end{align*}
    We conclude $f=0$ and $\Phi_{I, J}$ is injective.
    Recall that
    $$
    \mcal M_{n, k}=\bigoplus_{I, J\in I_{n, k}}\mcal M_{I, J},
    $$
    we have \eqref{iso of linear space} hold.
 \end{proof}
 Choose once and for all an ordering
 $$
 I_{n, k}=\{I_1,\cdots I_{\binom{n}{k}}\}.
 $$
 The linear space $\bigoplus_{I, J\in I_{n, k}}\mcal H_{k}$
 can be identified with
 $\mrm{Mat}_{\binom{n}{k}}(\mcal H_k)$. 
 \begin{prop}\label{matrix-thin}
 There is an algebra isomorphism
 $$
 \Phi_{n, k}:\mrm{Mat}_{\binom{n}{k}}(\mcal H_k)\to \mcal M_{n, k},
 $$
 where for any $X=(f_{ab})_{1\leq a, b\leq \binom{n}{k}}$
 $$
 \Phi_{n, k}(X)=\sum_{a, b=1}^{\binom{n}{k}}\Phi_{I_a, I_b}(f_{ab}).
 $$
 Moreover, there is an algebra isomorphism
 $$
 \Phi_{n}:\bigoplus_{k=0}^{n}\mrm{Mat}_{\binom{n}{k}}(\mcal H_k)\cong \bigoplus_{k=0}^{n}\mcal M_{n, k}.
 $$
 \end{prop}
 \begin{proof}
     By \eqref{iso of linear space}, we have $\Phi_{n, k}$ is an isomorphism of linear spaces.
     The remaining part is to prove $\Phi_{n, k}$ is an algebra homomorphism.

     Take $X=(f_{ab})$ and $Y=(g_{ab})$, then
     \begin{align*}
          \Phi_{n, k}(X)\ast \Phi_{n, k}(Y)=\sum_{a,b}\sum_{c, d}\Phi_{I_a, I_b}(f_{ab})\ast\Phi_{I_c, I_d}(g_{cd}).
     \end{align*}
     For any $L, L'\in \mcal Z_{n, k}$, 
     $$
     \Phi_{I_a, I_b}(f_{ab})\ast\Phi_{I_c, I_d}(g_{cd})(L, L')=\sum_{L''\in \mcal Z_{n, k}}\Phi_{I_a, I_b}(f_{ab})(L, L'')\Phi_{I_c, I_d}(g_{cd})(L'', L').
     $$
     By definition, the convolution vanishes unless $L\in \mcal Z_{I_a}$,  $L'\in \mcal Z_{I_d}$ and $I_b=I_c$.
     Suppose $L\in \mcal Z_{I_a}$,  $L'\in \mcal Z_{I_d}$ and $I_b=I_c$, then
    \begin{align*}
        \Phi_{I_a, I_b}(f_{ab})\ast\Phi_{I_c, I_d}(g_{cd})(L, L')&=\sum_{L''\in \mcal Z_{n, k}}\Phi_{I_a, I_b}(f_{ab})(L, L'')\Phi_{I_c, I_d}(g_{cd})(L'', L')\\
        &=\sum_{\red_{I_b}(L'')\in \mcal Y_k}f_{ab}(\red_{I_a}(L), \red_{I_b}(L''))g_{cd}(\red_{I_b}(L''), \red_{I_d}(L'))\\
        &=f_{ab}\ast g_{cd}(\red_{I_a}(L), \red_{I_d}(L'))\\
        &=\Phi_{I_a, I_d}(f_{ab}\ast g_{cd})(L, L').
    \end{align*}
    The second equality follows from Lemma \ref{thin-complete}.

    Therefore
    \begin{align*}
         \Phi_{n, k}(X)\ast \Phi_{n, k}(Y)&=\sum_{a,b}\sum_{c, d}\Phi_{I_a, I_b}(f_{ab})\ast\Phi_{I_c, I_d}(g_{cd})\\
         &= \sum_{a, b, c, d}\delta_{b,c}\Phi_{I_a, I_d}(f_{ab}\ast g_{cd})\\
         &= \sum_{a, d}\Phi_{I_a, I_d}(\sum_{b} f_{ab}\ast g_{bd})\\
    \end{align*}
    On the other hand
    $$
    (XY)_{ad}=\sum_{b} f_{ab}\ast g_{bd}.
    $$
    Hence we have
    $$
    \Phi_{n, k}(X)\ast \Phi_{n, k}(Y)=\Phi_{n, k}(XY).
    $$
    The proposition holds.
 \end{proof}
 Finally, by Theorem \ref{fourier iso}, we have thin flag realization of $\mcal{MH}_n$.
 \begin{thm}\label{thin-realization}
    There is an algebra isomorphism
     $$\mcal{MH}_n\cong \bigoplus_{k=0}^{n}\mcal M_{n, k}.$$ 
 \end{thm}

Recall the isomorphism $\Phi_n$ in Proposition \ref{matrix-thin}, 
let $\mrm T_i= \Phi_n\circ \Gamma_n(T_i)$ and $\mrm P_j=  \Phi_n\circ \Gamma_n(P_j)$.
Then we have
$$
\mrm P_j(L, L')=
\begin{cases}
1& L=L', L_j=0,\\
0 & \text{otherwise}
\end{cases}
$$
and
$$
\mrm T_i(L, L')=
\begin{cases}
q-1& L=L', L_{i-1}=L_i\subsetneq L_{i+1},\\
-1 & L=L', L_{i-1}=L_i= L_{i+1},\\
1 & L\sim_iL', \dim L_{i+1}/L_{i-1}=2,\\
q^{1/2}& L\sim_i L', \dim L_{i+1}/L_{i-1}=1,\\
0 & \text{otherwise}, 
\end{cases}
$$
where 
$L\sim_i L'$ means $L_i\neq L_i'$ and $L_j=L_j'$ for any $j\neq i$.

\section{The Geometric approach for the duality}
\subsection{The Fock space}
Define $\mathcal{X}_{r,k}$ as the set of all $r$-step partial flags in $V_k$ 
	$$
	\mathscr{X}_{r, k}=\{f=(0=F_0\subseteq F_1\subseteq \cdots \subseteq F_{r-1}\subseteq F_r=V_k)\}.
	$$
It admits a natural $GL_k$-action and thus we have a diagonal $GL_k$-action on $\mcal X_{r, k}\times \mcal Z_{n, k}$.
Let
$$
\Xi_{r|n,k}=\{A\in \mrm Mat_{r\times n}(\mbb N)\mid \sum_{i, j} a_{ij}=k,\ \sum_{i=1}^ra_{ij}\in \{0,1\},\ \forall 1\leq j\leq n\}.
$$
Similar to \cite[1.1]{BLM}, there is a one-one correspondence
$$
GL_k\backslash \mcal X_{r, k}\times \mcal Z_{n, k}\longleftrightarrow \Xi_{r|n,k}.
$$
Moreover, if $\sum_{i=1}^ra_{ij}\neq 0$, take 
$1\leq r_j\leq r$ be the integer such that $a_{r_jj}=1$, otherwise take $r_j=0$.
Then $\Xi_{r|n,k}$ is identified with the set of sequences $(r_1,\cdots, r_n)\in \{0,1, \cdots, r\}^{n}$
having $k$ nonzero elements.
The orbit corresponding to the matrix $A$ is denoted by $\mcal O_A$.

Let $\mcal W_{n, k}=\mbb C(v)_{GL_k}(\mcal X_{r, k}\times \mcal Z_{n, k})$ and 
$$
\mcal W_n=\bigoplus_{k=0}^{n}\mcal W_{n, k}.
$$
Let $e_A=e_{\mbf r}$ be the characteristic function of the orbit $\mcal O_A$, 
$\{e_A\mid A\in \Xi_{r|n, k}\}$ form a basis of $\mcal W_{n, k}$. 
Then the dimensions of these spaces are 
$$
\dim \mcal W_{n, k}=\binom{n}{k}r^k, \quad \dim \mcal W_{n}=\sum_{k=0}^{n}\dim \mcal W_{n, k}=(r+1)^n.
$$

Let $\Theta_{k}=\{A\in \mrm Mat_{r}(\mbb N)\mid \sum a_{ij}=k\}$.
By \cite{BLM}, there is a one-one correspondence
$$
GL_k\backslash \mcal X_{r, k}\times \mcal X_{r, k}\longleftrightarrow \Theta_{k}.
$$
and an isomorphism
$$\mcal S_{r, k}\cong \mbb C(v)_{GL_k}(\mcal X_{r, k}\times \mcal X_{r, k}).$$
The algebra $\mcal S_{r, k}$ is generated by $E_i, F_i$ and $H_a$ for $1\leq i\leq r-1$ and $1\leq a\leq r$.

There is a left $\mcal S_{r, k}$-action on $\mcal W_{n,k}$ defined by convolution:
for $f\in \mcal S_{r, k}, g\in \mcal W_{n, k}$, $F\in \mcal X_{r, k}$ and $L\in \mcal Z_{n,k}$
$$
f\ast g(F, L)=\sum_{F'\in \mcal X_{r, k}}f(F, F')g(F', L).
$$

For any $0\leq d\leq n$ and $A\in \Xi_{r|n, d}$, let $[A]=v^{-\sum_{i>k,\ j<l}a_{ij}a_{kl}}e_A$.
We compute the left $\bigoplus_{k=0}^{n}\mcal S_{r, k}$-action.
\begin{prop}\label{schur-action}
    For any $[A]\in \mcal W_{n, k}$ $1\leq h\leq r-1$ and $1\leq i\leq r$, the left $\mcal S_{r, k}$-action is given by the following formulas.
    \begin{align*}
        E_h\ast [A]=&\sum\limits_{p \in [1, n],a_{h+1, p}>0}v^{\sum_{j>p}(a_{hj}-a_{h+1,j})}[A+E_{h,p}-E_{h+1,p}];\\
        F_h\ast [A]=&\sum\limits_{p \in [1, n],a_{h, p}>0}v^{\sum_{j<p}(a_{h+1,j}-a_{hj})}[A-E_{h,p}+E_{h+1,p}];\\
        H_i^{\pm 1}\ast [A]=&v^{\mp\sum_{1\leq j \leq n} a_{ij}}[A].
    \end{align*}
\end{prop}
\begin{proof}
    Recall that 
    $$
    \mcal Z_{n,k}=\bigsqcup_{I\in I_{n, k}}Z_I
    $$
    and we have a $GL_k$-equivariant bijection between $Z_I$ and $\mcal Y_k$ for any fixed $I$.
    Thus we have
    $$
    \mbb C(v)_{GL_k}(\mcal X_{r, k}\times \mcal Z_{n, k})\cong \bigoplus_{I\in I_{n, k}} \mbb C(v)_{GL_k}(\mcal X_{r, k}\times \mcal Z_{I}) \cong \bigoplus_{I\in I_{n, k}} \mbb C(v)_{GL_k}(\mcal X_{r, k}\times \mcal Y_{k}).
    $$
    Moreover, this is a $\mcal S_{r, k}$-module isomorphism which can be seen from the definition.
    
    Therefore, using a similar argument in \cite[Lemma 3.2]{BLM}, we can calculate the action for $e_A$. 
    Then the identities follow.
\end{proof}
Let 
$$
MS_{r, n}=\bigoplus_{k=0}^{n}\mcal S_{r, k}, 
$$
then Proposition \ref{schur-action} induces a left $MS_{r, n}$-action on $\mcal W_n$.

    Consider the quantum group $U_{v}(\mathfrak{gl}_r)$, we denote its generators by $\mbf E_i, \mbf F_i, \mbf H_a^{\pm1}$ for $1\leq i< r$ and $1\leq a\leq r$.
    It is clear that there are surjective algebra homomorphisms from the quantum group to $q$-Schur algebras:
    $$
    \Psi_k:U_{v}(\mathfrak{gl}_r)\to \mcal S_{r, k}, 1\leq k\leq n.
    $$
    For $k=0$, we take $\mcal S_{r, 0}=\mbb C(v)$ and $\Psi_0(\mbf E_i)=\Psi_0(\mbf F_i)=0$, $\Psi_0(\mbf H_a^{\pm 1})=1$.
    Then we have
    \begin{lem}\label{surj}
        There is a surjective algebra homomorphism
        \begin{align*}
            \Psi: U_{v}(\mathfrak{gl}_r)&\to \bigoplus_{k=0}^n \mcal S_{r, k}\\
            x&\mapsto (\Psi_0(x), \Psi_1(x),\cdots, \Psi_n(x)).
        \end{align*}
    \end{lem}
    \begin{proof}
        Take $C=\prod_{a=1}^r\mbf H_a^{-1}$, then we have for any $0\leq k\leq n$
        \begin{align*}
            \Psi_k(C)&=\sum_{D}v^{\sum_{i=1}^{r}d_i}[D]\\
                    &= v^{k}id_{\mcal S_{r,k}},
        \end{align*}
        where $D$ runs over all diagonal matrices in $\Theta_k$.
        Define the polynomial
        $$
        p_{k, n}(z)=\prod_{\substack{0\leq j\leq n\\j\neq k}}\frac{z-v^{j}}{v^k-v^j},
        $$
        we have $p_{k, n}(v^{j})=\delta_{kj}$. Then for any $0\leq j\leq n$, we have
        $$
        \Psi_j(p_{k, n}(C))=\delta_{kj}id_{\mcal S_{r,j}}.
        $$
        
        For any $(s_0, s_1,\cdots, s_n)\in \oplus_{k=0}^n \mcal S_{r, k}$, 
        there exist $(x_0, \cdots, x_n)$ such that $\Psi_k(x_k)=s_k$. Let
        $$
        x=\sum_{k=0}^n p_{k, n}(C)x_k,
        $$
        we have $\Psi(x)=(s_0,s_1,\cdots, s_n)$ by construction.
        Therefore, $\Psi$ is a surjective algebra homomorphism.
    \end{proof}
    With this surjective algebra homomorphism, we have a well-defined $ U_{v}(\mathfrak{gl}_r)$-action induced by Proposition \ref{schur-action}.

    Next, we compute the right $\bigoplus_{k=0}^{n}\mcal M_{n, k}$-action on $\mcal W_n$.
    For any $0\leq k\leq n$, we define a symmetric group $\mcal S_n$-action on $\Xi_{r|n, k}$ as follows.
    For any $A\in \Xi_{r|n, k}$ and simple reflection $s_i$, $1\leq i\leq n-1$, 
    $s_iA$ is the matrix obtained by exchanging the $i$-th column and $i+1$-th column of $A$.
\begin{prop}\label{hecke action}
     For any $[A]\in \mcal W_{n, k}$ whose corresponding sequence is $(r_1,\cdots, r_n)$, 
     the right $\mcal M_{n, k}$-action is given by the following formulas.
     $$
     [A]\ast \mrm T_i=
     \begin{cases}
    v[s_iA]  & 0<r_i<r_{i+1}\\
    (v^2-1)[A]+v[s_iA]   & 0=r_i<r_{i+1}\\
    v^2[A]   &0<r_i=r_{i+1}\\
    -[A]  &0=r_i=r_{i+1}\\
     (v^2-1)[A]+v[s_iA]    &0<r_{i+1}<r_i\\
        v[s_iA] &0=r_{i+1}<r_i\\
     \end{cases}
     $$
     and
     $$
     [A]\ast \mrm P_j=
     \begin{cases}
       [A]  & \text {if } r_1=r_2=\cdots=r_j=0\\
        0 & \text{ otherwise }, 
     \end{cases}
     $$
\end{prop} 
\begin{proof}
    We only need to compute $e_A\ast \mrm T_i$.
    \begin{align*}
        e_A\ast \mrm T_i(F, L)=\sum_{L'\in \mcal Z_{n, k}}e_{A}(F, L')\mrm T_i(L', L).
    \end{align*}

    If $r_i\neq 0$ and $r_{i+1}\neq 0$, 
    we have $\mrm T_i(L', L)\neq 0$ if and only if $L'_j=L_j$ for all $j\neq i$ and $L_i\neq L'_i$.
    In this case, $\mrm T_i(L', L)=1$.
    
    For $r_i<r_{i+1}$, if $e_A(F, L')\neq 0$, we have
    $$
    L_i'=L_{i-1}+F_{r_i}\cap L_{i+1},
    $$
    and $e_A\ast \mrm T_i=e_{s_iA}$.

    For $r_i>r_{i+1}$, we have $e_A(F, L')\neq 0$ if and only if 
    $$
    L_i'\neq L_{i-1}+F_{r_{i+1}}\cap L_{i+1}.
    $$
    If $L_i=L_{i-1}+F_{r_{i+1}}\cap L_{i+1}$, then we have 
    \begin{align*}
        e_A\ast \mrm T_i(F, L)&=\sum_{L'\in \mcal Z_{n, k}}e_{A}(F, L')\mrm T_i(L', L)= q.
    \end{align*}
     If $L_i\neq L_{i-1}+F_{r_{i+1}}\cap L_{i+1}$, then we have 
    \begin{align*}
        e_A\ast \mrm T_i(F, L)&=\sum_{L'\in \mcal Z_{n, k}}e_{A}(F, L')\mrm T_i(L', L)= q-1.
    \end{align*}
    Thus we have
    $$
    e_A\ast \mrm T_i=(q-1)e_{A}+qe_{s_iA}.
    $$

    For $r_i=r_{i+1}$, we have any $L'\in \mcal Z_{n, k}$ such that $\mrm T_i(L', L)\neq 0$ satisfies
    $(F, L')\in \mcal O_A$. Thus we have
    $$
    e_A\ast \mrm T_i=qe_{A}.
    $$

    If $0=r_i<r_{i+1}$, we have $L_{i-1}=L_{i}'\subsetneq L_{i+1}$. 
    Then $\mrm T_i(L', L)\neq 0$ if $L\sim_i L'$ or $L=L'$. In both cases, the choice of $L'$ is fixed.
    If $L\sim_i L'$, then 
      \begin{align*}
        e_A\ast \mrm T_i(F, L)&=\sum_{L'\in \mcal Z_{n, k}}e_{A}(F, L')\mrm T_i(L', L)= q^{1/2}.
    \end{align*}
      If $L=L'$, then 
      \begin{align*}
        e_A\ast \mrm T_i(F, L)&=\sum_{L'\in \mcal Z_{n, k}}e_{A}(F, L')\mrm T_i(L', L)= q-1.
    \end{align*}
    Thus we have 
    $$
    e_A\ast \mrm T_i=(q-1)e_A+q^{1/2}e_{s_iA}.
    $$

    If $0=r_{i+1}<r_i$, we have $L_{i-1}\subsetneq L_{i}'=L_{i+1}$. 
    Then $\mrm T_i(L', L)\neq 0$ if $L\sim_i L'$ so the choice of $L'$ is also fixed.
    Therefore, we have
    $$
    e_A\ast \mrm T_i=q^{1/2}e_{s_iA}.
    $$

    Finally, if $0=r_i=r_{i+1}$, we have $L_{i-1}=L_{i}'= L_{i+1}$.
    Then $\mrm T_i(L', L)\neq 0$ if $L=L'$ and we have
    $$
    e_A\ast \mrm T_i=-e_{A}.
    $$
    The proposition holds.
\end{proof}
This action induces the right $\bigoplus_{k=0}^{n}\mcal M_{n, k}$-action on $\mcal W_n$.

To compare with the duality established in \cite{W26}, we introduce an algebra automorphism on $\bigoplus_{k=0}^{n}\mrm{Mat}_{\binom{n}{k}}(\mcal H_k)$.

    Define 
    $$
    \varphi_k: \mcal H_k\to \mcal H_k, \quad \varphi_k(T_i)=(q-1)-T_i=-qT_i^{-1}
    $$ 
    and 
    $$
    \mrm S_k=\sum_{I\in I_{n, k}}(-1)^{\sum_{j\notin I}j}E_{I, I}\in \mrm{Mat}_{\binom{n}{k}}(\mcal H_k).
    $$
    It is clear that $-qT_i^{-1}$ satisfies the defining relations for $T_i$, so $\varphi_k$ is an algebra homomorphism. 
    Moreover, we have
    \begin{align*}
         \varphi_k^2(T_i)&=\varphi_k((q-1)-T_i)\\
         &=q-1-\varphi_k(T_i)\\
         &= T_i.
    \end{align*}
    Thus, $\varphi_k$ is an algebra automorphism.
    By definition, $\varphi_k$ induces an algebra automorphism on $\mrm{Mat}_{\binom{n}{k}}(\mcal H_k)$, 
    which we still denote by $\varphi_k$.
    We define the following automorphism
    \begin{align*}
         \kappa: \bigoplus_{k=0}^{n}\mrm{Mat}_{\binom{n}{k}}(\mcal H_k) &\to  \bigoplus_{k=0}^{n}\mrm{Mat}_{\binom{n}{k}}(\mcal H_k)\\
         (A_0, \cdots, A_n)&\mapsto (\mrm S_0^{-1}\varphi_{0}(A_0)\mrm S_0, \mrm S_1^{-1}\varphi_{1}(A_1)\mrm S_1,\cdots, \mrm S_n^{-1}\varphi_{n}(A_n)\mrm S_n).
    \end{align*}

    Therefore, we have the new generators for $\bigoplus_{k=0}^{n}\mcal M_{n, k}$:
    $$
    \widetilde{\mrm T}_i=\Phi_n\circ \kappa\circ \Gamma_n(T_i), \quad  \widetilde{\mrm P}_j=\Phi_n\circ \kappa\circ \Gamma_n(P_j)=\mrm P_j.
    $$
    Then using Proposition \ref{hecke action}, we have the following corollary
    \begin{cor}
        For any $[A]\in \mcal W_{n, k}$ whose corresponding sequence is $(r_1,\cdots, r_n)$, the following formula holds.
     $$
     [A]\ast \widetilde{\mrm T}_i=
     \begin{cases}
   (v^2-1)[A]-v[s_iA]  & r_i<r_{i+1},\\
    -[A]   &r_i=r_{i+1},\\
     -v[s_iA]    &r_{i+1}<r_i.\\
     \end{cases}
     $$
    \end{cor}
    \begin{rem}
        Our construction is compatible with \cite[Section 3]{W26} by the following identification.
        For $A\in \Xi_{r|n, k}$ associates with $(r_1,\cdots, r_n)$,
        $$
        [A]\longleftrightarrow u_{r+1-r_1}\otimes \cdots \otimes u_{r+1-r_n}.
        $$
        Moreover, for the generators
        \begin{align*}
             E_h&\longleftrightarrow E_{r-h}\\
        F_h&\longleftrightarrow F_{r-h}\\
        H_a&\longleftrightarrow K_{r+1-a}^{-1}\\
        \widetilde{\mrm T_i}&\longleftrightarrow  T_i\\
         \widetilde{\mrm P_j}&\longleftrightarrow  P_j
        \end{align*}
       where the right hand side are the corresponding generators in \cite{W26}.
    \end{rem}
    
\subsection{The geometric approach}
Recall Pouchin's result in \cite{P}.
\begin{thm}[\cite{P}]\label{thm p}
		Let $M$ and $N$ be two sets equipped with the $G$-action, if $M$ and $N$ satisfy the following conditions.
		\begin{enumerate}
			\item $ N=\bigsqcup_{i \in I} N_i $, where $I$ is a finite set,
			\item for any $i \in I$, there is a surjective $G$-equivariant map, $\phi_i: M \rightarrow N_i$, which has finite fibers of constant cardinality $m_i$, 
			\item there exists a $d \in I$ such that $\phi_{d}$ is a bijection, 
		\end{enumerate}
		then for the algebras $A=\mathbb{C}_G(N \times N)$, $B=\mathbb{C}_G(M \times M)$ and the space $C=\mathbb{C}_G(N \times M)$,
		\begin{align*}
			\operatorname{End}_B(C)\cong A, \ \operatorname{End}_A(C)\cong B.
		\end{align*}
	\end{thm}
    \begin{rem}
		Theorem \ref{thm p} still holds when we replace the complex number field $\mathbb{C}$ with the ring $\mbb C(v)$.
	\end{rem}

Then we have
\begin{prop}
    For $r\geq n$, we have the following isomorphism.
    $$
    \End(MS_{r, n})(\mcal W_n)\cong \MH, \quad  \End(\MH)(\mcal W_n)\cong MS_{r, n}
    $$
\end{prop}
\begin{proof}
    We check that $\mcal X_{r, k}$ and $\mcal Z_{n,k}$ satisfy the conditions in Theorem \ref{thm p}.
    Let
    $$
    \Lambda_{r,k}=\{\mbf{a}=(a_1, \cdots, a_r)\in \mathbb{N}^r \mid \sum^{r}_{i=1}a_i=k\}.
    $$
    and 
    $$
    \Omega=\{(\epsilon_1, \cdots, \epsilon_n, 0\cdots , 0)\in \mathbb{N}^r \mid \epsilon_i\in \{0, 1\},  \sum^{n}_{i=1}\epsilon_i=k\}.
    $$

    For any $\mbf a$, we define
    $$\mathcal{X}_{\mbf{a}} = \{f\in \mathcal{X}_{r, k} | \dim (F_{i}/F_{i-1})=a_i\}$$
    and 
    $$\mathcal{X}_{\Omega} =\bigsqcup_{\mbf a\in \Omega}\mathcal{X}_{\mbf{a}}.$$
    Then we have the decomposition
    $$
    \mathcal{X}_{r, k} =\mathcal{X}_{\Omega}\bigsqcup_{\mbf a\in \Lambda_{r, k}\setminus \Omega}\mathcal{X}_{\mbf{a}}.
    $$

    By \cite[Section 3]{P}, we have a  $GL_k$-equivariant surjective map
    $$
    \phi_{\mbf a}: \mcal Y_k\to \mcal X_{\mbf a}
    $$
    Then using the $GL_k$-equivariant surjective $\mcal Z_{n, k}\to \mcal Y_k$, 
    we have the natural $GL_k$-equivariant surjective map
    $$
    \tilde{\phi}_{\mbf a}:\mcal Z_{n, k}\to X_{\mbf a}
    $$
    for $\mbf a\in \Lambda_{r, k}\setminus \Omega$.
    We define
    \begin{align*}
         \tilde{\phi}_{\omega}:\mcal Z_{n, k}&\to X_{\Omega}\\
         (L_1, \cdots L_n)&\mapsto  (L_1, \cdots L_n, V_k, \cdots, V_k).
    \end{align*}
    It is straightforward to check that $\tilde{\phi}_{\omega}$ is a bijection. 
    Besides, maps $\tilde{\phi}_{\mbf a}$ and $\tilde{\phi}_{\omega}$ have finite fibers of constant cardinality.

    Thus we have
    $$
    \End(\mcal S_{r, k})(\mcal W_{n, k})\cong \mcal M_{n, k}, \quad  \End_{\mcal M_{n, k}}(\mcal W_{n, k})\cong \mcal S_{r, k}.
    $$
    Then taking the direct summand over $k$, the proposition holds.
\end{proof}

By Lemma \ref{surj}, we have the following theorem
\begin{thm}
    The left $U_{v}(\mfk{gl}_r)$-action and the right $\mathcal{MH}_n$-action on $\mcal{W}_n$ commute. 
		They form a double centralizer for $r\geq n$, i.e., 
		$$\End_{U_{v}(\mfk{gl}_r)}(\mcal W_n) \cong \mathcal{MH}_n, \quad
		U_{v}(\mfk{gl}_r)\to \End_{\mathcal{MH}_n}(\mathcal{W}_n) \text{ is surjective}.$$ 
\end{thm}

\end{document}